\documentclass[11pt]{article}

\usepackage[margin=1in]{geometry}
\usepackage{setspace}
\usepackage{amsmath,amsfonts,amssymb,mathtools}

\usepackage{amsthm}

\usepackage{times}
\usepackage[varg]{txfonts}
\usepackage{bm}

\usepackage{algorithm}
\usepackage{algpseudocode}

\usepackage{booktabs}

\usepackage{xcolor}
\usepackage[font=small,labelfont=bf]{caption}
\usepackage{url}
\usepackage{natbib}
 \bibpunct[, ]{(}{)}{,}{a}{}{,}%
\usepackage[colorlinks=true,linkcolor={blue!60!black},citecolor={blue!60!black},urlcolor={blue!60!black},linkbordercolor={0 1 0},citebordercolor={0 1 0},urlbordercolor={0 1 0},hypertexnames=false]{hyperref}

\newtheorem{theorem}{Theorem}
\newtheorem{proposition}{Proposition}

\newtheorem{corollary}{Corollary}
\newtheorem{remark}{Remark}
\newtheorem{definition}{Definition}
\newtheorem{example}{Example}

\newcommand{\Pay}{\Pi}
\newcommand{\cm}{CM}
\DeclareMathOperator{\supp}{supp}
\DeclareMathOperator{\conv}{conv}

\usepackage{natbib}
 \bibpunct[, ]{(}{)}{,}{a}{}{,}%
\newcounter{ecompanion}

\newcommand{\ecompanionsection}[1]{%
  \refstepcounter{ecompanion}%
  \section*{Appendix \Alph{ecompanion}: #1}%
  \addcontentsline{toc}{section}{Appendix \Alph{ecompanion}: #1}}

\begin{document}
\hypersetup{pdfborder={0 0 1}}

\title{\Large\bfseries A Note on ``Equilibrium Identification and Selection in Finite Games'': Counterexamples to Completeness and a Corrected Termination Certificate}

\author{
Hyunwoo Lee\thanks{Department of Industrial Engineering and Management Sciences, Northwestern University, Evanston, Illinois 60208. Email: \texttt{hyunwoo.lee@northwestern.edu}} \and
Robert Hildebrand\thanks{Grado Department of Industrial and Systems Engineering, Virginia Tech, Blacksburg, Virginia 24061. Email: \texttt{rhil@vt.edu}}
}

\date{\today}

\maketitle

\begin{abstract}
Cr\"onert and Minner (2024, Operations Research) propose the exhaustive sample generation method (eSGM), a column-and-row generation algorithm for finite games. They claim that it returns all Nash equilibria upon termination, and their equilibrium selection procedure relies on this claim. We show that the claim fails already for the class of knapsack games used in their computational study. In a nondegenerate two-player knapsack game with three items, the eSGM, started from their initialization, returns only a pure equilibrium and misses two mixed equilibria, one of which is better for both players. A pure equilibrium can also be missed, and on larger games from their generator the eSGM misses equilibria too. We identify where the proof fails, replace the candidate subproblem by a pricing problem over beliefs, and prove that the corrected eSGM returns exactly the set of Nash equilibria. The pricing problems are infeasible exactly when the sample contains every strategy that is not strictly dominated; for the knapsack games, a compact mixed-integer linear relaxation certifies this. Since deciding whether a sample contains the supports of all equilibria is coNP-hard, any polynomial-time termination test that never accepts an incomplete sample must, unless P = NP, sample more strategies than necessary on some games.
\end{abstract}


\section{Introduction}\label{sec:intro}

\citet{CronertMinner2024} (henceforth \cm) study finite games whose action sets are described implicitly by inequalities and are too large to be written in normal form. Their first research question asks how to identify \emph{all} Nash equilibria of such a game; their second asks how to select the most probable one among them, following \citet{Harsanyi1995}. Exact methods for integer programming games typically compute a single equilibrium; for example, the sampled generation method (SGM) of \citet{CarvalhoLodiPedroso2022} and the cut-and-play algorithm of \citet{CarvalhoDragottoLodiSankaranarayanan2026} each compute one mixed equilibrium \citep[for an overview, see][]{CarvalhoDragottoLodiSankaranarayanan2023}. For a bimatrix game given explicitly, in contrast, all equilibria can be enumerated \citep{AvisRosenbergSavaniVonStengel2010}. Double oracle methods for zero-sum games also grow strategy sets iteratively \citep{McMahanGordonBlum2003}, and support enumeration methods search over supports for a single equilibrium \citep{PorterNudelmanShoham2008}. To enumerate all equilibria when the action sets are large, \cm\ extend the SGM to the exhaustive sample generation method (eSGM). The eSGM alternates between a master problem and two subproblems. The master problem enumerates all equilibria of a sampled game, using an $n$-player extension of the mixed-integer programming (MIP) formulation MIP-Nash \citep{SandholmGilpinConitzer2005}. Subproblem~I adds best responses to the current sampled equilibria. Subproblem~II adds \emph{candidate equilibria}: pure strategy profiles outside the sample that satisfy a condition, which we call the \emph{candidate condition}, claimed to be necessary for being part of an equilibrium. Theorem~1 of \cm\ (\cm-Theorem~1 below) states that every unsampled pure strategy in the support of an equilibrium satisfies this condition. \cm-Theorem~2 concludes that, upon termination, the eSGM returns all pure equilibria and all mixed equilibria with unique support in pure strategies. The equilibrium selection procedure of \cm\ (their Section~2.3) relies on this conclusion, because it is applied to the final sample and to the returned set of equilibria. To our knowledge, the eSGM is the first, and so far the only, method that aims both to enumerate all Nash equilibria, including mixed ones, of integer programming games, and more generally of finite games whose action sets are described by inequalities and are too large to be written in normal form, and to select among them \citep[see also the survey of][]{CarvalhoDragottoLodiSankaranarayanan2025}. Its completeness is therefore essential for equilibrium selection in such games.

This note shows that \cm-Theorems~1 and~2 are not correct and proposes a correction. All our counterexamples are knapsack games of the kind on which \cm\ evaluate the eSGM, started from the initialization of their computational study. Our contributions are as follows.
\begin{enumerate}
\item We give a nondegenerate two-player knapsack game with three items in which the eSGM returns only one of the three Nash equilibria (Section~\ref{sec:cex}). It misses both mixed equilibria, and one of them gives both players a strictly higher payoff than the returned equilibrium. This does not depend on the implementation choices that the description of \cm\ leaves open (Section~\ref{sec:esgm}). A second knapsack game shows that, under some of these choices, even a pure equilibrium can be missed. The Pareto-optimal and welfare-maximizing variants of the eSGM proposed by \cm\ also fail on the first game: they report a Pareto-dominated equilibrium (Section~\ref{sec:conc}).
\item We locate the steps of the proof of \cm-Theorem~1 that fail. In our first example, the sample at termination is closed under best responses to all mixed profiles supported on it, and no pure profile outside the sample satisfies the candidate condition. Moreover, a strategy used in both mixed equilibria is not a best response to any pure strategy of the competitor, so a per-player test, which adds only the tested strategy, fails as well. Neither of these two strengthenings detects the missed equilibria from this sample. The eSGM does guarantee three things: every returned profile is an equilibrium, the returned set consists of exactly the equilibria supported on the final sample, and, under a suitable implementation of the candidate condition, all pure equilibria are found (Section~\ref{sec:guarantee}).
\item We replace subproblem~II by a pricing problem over \emph{beliefs}, that is, distributions over the competitors' pure profiles. We prove that the resulting algorithm terminates after finitely many iterations with exactly the set of all Nash equilibria (Section~\ref{sec:fix}). Infeasibility of the pricing problems alone certifies completeness. It is equivalent to the sample containing every strategy that is not strictly dominated by a mixed strategy, and it can be checked by optimizing over the unsampled strategies, without enumerating the action sets. When payoffs are affine in a few features of the competitors' decisions, beliefs enter the pricing problem only through the expected features. For the knapsack games of \cm, these are the means of the competitors' strategies, and the pricing problem has a compact mixed-integer linear relaxation that preserves the guarantee; for the lot-sizing games of \cm, they are the node throughputs of a network flow, and the pricing problem is an exact mixed-integer linear program.
\item We point out that deciding whether a given sample already contains the supports of all equilibria is coNP-hard, even for explicit two-player games and singleton samples, and coNP-complete for two-player games. Hence, unless P = NP, every termination test that runs in polynomial time and never accepts an incomplete sample, including ours, samples more strategies than necessary on some games (Section~\ref{sec:conservative}). Computational experiments on random knapsack games, small ones with enumerated action sets and larger ones from the generator of \cm, show how often the eSGM misses equilibria and how much larger the sample of the corrected eSGM is (Section~\ref{sec:num}).
\end{enumerate}

\section{The eSGM and Its Completeness Claim}\label{sec:esgm}

To ease comparison with the original paper, we follow the notation of \cm\ where possible. A finite game has players $N=\{1,\dots,n\}$; player $p$ chooses a pure strategy $x^p$ from a finite action set $X^p$ and receives payoff $\Pay^p(x^p,x^{-p})$, where $x^{-p}\in X^{-p}=\prod_{q\neq p}X^q$, and $X=\prod_{p\in N}X^p$. For a finite set $A$, $\Delta(A)$ is the set of probability distributions on $A$. A mixed strategy of player $p$ is an element of $\Delta(X^p)$, payoffs are extended to mixed strategies and profiles by expectation, and $\Phi$ denotes the set of all (pure and mixed) Nash equilibria of the game. As in \cm, $\varphi$ denotes equilibria and other profiles computed by the eSGM; $\sigma$ denotes arbitrary mixed strategies and profiles. A \emph{sample} is a product set $S=\prod_{p\in N}S^p$ with $\emptyset\neq S^p\subseteq X^p$, and $S^{-p}=\prod_{q\neq p}S^q$. Numbers such as \cm\ (21) refer to equations of \cm; \eqref{eq:pricing} to \eqref{eq:pricing-mean} are equations of this note. We write $\Phi_S$ for the set of all Nash equilibria of the \emph{sampled game}, that is, the game restricted to $S$, and identify mixed profiles of the sampled game with mixed profiles of the original game supported on $S$.

Given $S$, the eSGM performs the following steps (\cm, Sections 2.2.2 to 2.2.5 and Figure~1).
\begin{itemize}
\item \emph{Master problem.} Compute $\Phi_S$ with an $n$-player version of MIP-Nash.
\item \emph{Subproblem I (best responses), \cm\ (18) and (19).} For every $\varphi\in\Phi_S$ and every $p\in N$, \cm\ maximize $\Pay^p(x^p,\varphi^{-p})$ over $x^p\in X^p\setminus S^p$ subject to $\Pay^p(x^p,\varphi^{-p})\ge \Pay^p(\varphi)$, and collect the solutions in $X^p_b$. In our analysis, $X^p_b$ consists of all $x^p\in X^p\setminus S^p$ that satisfy \cm\ (19) for some $\varphi\in\Phi_S$, a superset of the maximizers of \cm\ (18); Propositions~\ref{prop:main} and~\ref{prop:nopure} and Example~\ref{ex:pure} also hold if only maximizers are kept.
\item \emph{Subproblem II (candidate equilibria), \cm\ (21) and (22).} If $X^p_b=\emptyset$ for all $p$ (\cm, Figure~1), find pure profiles $x_c=(x_c^p,x_c^{-p})$ with
\begin{gather}
\Pay^p(x_c^p,x_c^{-p}) \ \ge\ \Pay^p(x^p,x_c^{-p}) \quad \forall x^p\in S^p,\ \forall p\in N, \tag*{\cm\ (21)}\label{eq:cm21}\\
x_c^p\in X^p\setminus S^p,\quad x_c^{-p}\in X^{-p}\setminus S^{-p}. \tag*{\cm\ (22)}\label{eq:cm22}
\end{gather}
These profiles are enumerated through \cm\ (23) with the cuts \cm\ (24) and (25), followed by a reduction step that keeps, for each player $p$ other than the one optimized in \cm\ (23) and each $x_c^{-p}$, only the candidates with the highest payoff to $p$; the set of identified candidates is $X_c$.
\item \emph{Update (\cm, Figure~1) and termination, \cm\ (26) and (27).} Strategies in $X_b^p$ and the components of the profiles in $X_c$ are added to the sample. The algorithm stops when $X^p_b=\emptyset$ for all $p$ and $X_c=\emptyset$.
\end{itemize}
We call \cm\ (21) and (22) together the \emph{candidate condition}. Besides the choice in subproblem~I above, the description of \cm\ leaves two choices open, and we consider both options of each. First, for two players, \cm\ (22) as written requires both components of a candidate to be unsampled (the \emph{literal reading}), whereas the box for subproblem~II in \cm's Figure~1 describes the candidates as a subset of $X\setminus S$, which requires only one unsampled component (the \emph{relaxed reading}); in both readings, \cm\ (21) must hold for all players, as the figure also states. Second, subproblem~II is solved either only when subproblem~I adds no strategy, as in \cm's Figure~1, or in every iteration; we call these the two \emph{orders of the subproblems}. The cuts and the reduction step of \cm\ only remove candidates, so we analyze the examples without them: if no profile satisfies the candidate condition, the version with cuts finds no candidate either.

\cm\ state the following two results.

\begin{quote}
\noindent\textbf{\cm-Theorem 1.} \emph{Any pure strategy $x_c^p$ in the support of a mixed strategy Nash equilibrium, that is not already part of the sample $S$, satisfies constraint (21) and will thus be part of $X_c$.}

\smallskip
\noindent\textbf{\cm-Theorem 2.} \emph{Upon termination, the eSGM algorithm yields the full set of Nash equilibria (i.e., all pure equilibria and all mixed Nash equilibria with unique support in pure strategies) to the original finite game.}
\end{quote}

They describe \cm\ (21) and (22) as ``(necessary, but not sufficient) proxy conditions'' for a profile to be part of an equilibrium, and write that ``while the described search for new candidates is formulated for pure strategies, it fully covers mixed strategy Nash equilibria, as Theorem 1 shows'' (\cm, Section~2.2.4). They also state that ``for the eSGM the identified solution does not change with the used initialization'' (\cm, Section~2.2.1).

The formulation of MIP-Nash in \cm\ (17) declares the payoff variables nonnegative. Adding a constant to a player's payoffs before the master problem is solved changes neither the equilibria nor any step of the eSGM, so we state payoffs without this shift.

\section{Counterexamples in the Knapsack Game}\label{sec:cex}

In the knapsack game of \cm\ (their Section~3.1; \cm\ (48) to (50)), each player $p$ chooses a set of items from $I$, which \cm\ call technologies, represented by a binary vector $x^p\in\{0,1\}^{I}$ subject to the budget constraint $\sum_{i\in I}w^p_ix^p_i\le W^p$ and receives the payoff $\sum_{i\in I}v^p_ix^p_i+\sum_{i\in I}c^{pq}_ix^p_ix^q_i$, where $q$ denotes the other player. Our examples have two players, and the budgets admit any single item but no two, that is, $w^p_i\le W^p<w^p_i+w^p_j$ for all $i\neq j$. Then $X^p=\{t_0,t_1,\dots,t_{|I|}\}$, where $t_0$ is the zero vector (no item) and $t_i$ is the $i$th unit vector. A player $p$ who selects item $i$ receives $v^p_i$, plus $c^{pq}_i$ if the competitor selects the same item; a player who selects no item receives $0$. For explicit strategies, $\Pay^p(x^1,x^2)$ denotes the payoff of player $p$ at the profile $(x^1,x^2)$, with the strategy of player~1 first; expressions such as $\Pay^p(x,\sigma^{-p})$ with a generic own strategy $x$ keep the convention of Section~\ref{sec:esgm}.

All parameters of the examples are integers in $[-100,100]$. With $w^p_i=1$, the budget $W^p=1$ equals $\lfloor\frac{m}{11}\sum_iw^p_i\rfloor$ in \cm\ (51), for example for $m=4$ in Example~\ref{ex:main} and $m=6$ in Example~\ref{ex:pure}. Both games therefore satisfy the parameter ranges of the instance generator of \cm\ (their Section~3.1.2; \cm\ (51)), with fewer items than in their experiments. We initialize the eSGM as in the computational study of \cm, with the profile $x_{LB}$ in which each player chooses an optimal strategy when the competitor selects no item (\cm, Section~2.2.1 and the beginning of Section~3). Mixed strategies are written as convex combinations of pure strategies, and $e_k$ denotes the equilibria of Example~\ref{ex:main}.

\subsection{Missed Mixed Equilibria}

\begin{example}\label{ex:main}
Let $I=\{1,2,3\}$, $v^1=(-1,2,1)$, $c^{12}=(6,-2,6)$, $v^2=(0,1,4)$ and $c^{21}=(3,4,-6)$. Player~1 gains when both players select item 1 or item 3 and loses when both select item 2; player~2 gains when both select item 1 or item 2 and loses when both select item 3. Each cell lists $(\Pay^1,\Pay^2)$; player~1 chooses the row and player~2 the column:
\begin{center}\vspace*{0.3\baselineskip}
\begin{tabular}{c|cccc}
 & $t_0$ & $t_1$ & $t_2$ & $t_3$\\ \hline
$t_0$ & $(0,0)$ & $(0,0)$ & $(0,1)$ & $(0,4)$\\
$t_1$ & $(-1,0)$ & $(5,3)$ & $(-1,1)$ & $(-1,4)$\\
$t_2$ & $(2,0)$ & $(2,0)$ & $(0,5)$ & $(2,4)$\\
$t_3$ & $(1,0)$ & $(1,0)$ & $(1,1)$ & $(7,-2)$
\end{tabular}
\end{center}
\vspace{0.4\baselineskip}
The game is nondegenerate in the sense of \citet[Definition~2.6]{vonStengel2002}, and support enumeration gives exactly three equilibria:
\[
\begin{aligned}
e_1&=(t_3,\,t_2),\\
e_2&=\big(\tfrac13 t_1+\tfrac23 t_3,\ \tfrac13 t_1+\tfrac23 t_2\big),\\
e_3&=\big(\tfrac23 t_1+\tfrac13 t_3,\ \tfrac23 t_1+\tfrac13 t_3\big),
\end{aligned}
\]
with payoffs $(1,1)$, $(1,1)$ and $(3,2)$, respectively. Equilibrium $e_3$ gives both players a strictly higher payoff than $e_1$ and $e_2$. The supports are pairwise distinct, so the qualifier ``with unique support in pure strategies'' in \cm-Theorem~2 excludes none of them.
\end{example}

\begin{proposition}\label{prop:main}
In Example~\ref{ex:main}, the eSGM initialized with $x_{LB}$, that is, with $S=\{t_2\}\times\{t_3\}$, terminates after two iterations and returns $\{e_1\}$, under both readings of \cm\ (22) and both orders of the subproblems. In particular, it misses $e_2$ and $e_3$.
\end{proposition}

\begin{proof}
Since $v^1=(-1,2,1)$ and $v^2=(0,1,4)$, we have $x_{LB}=(t_2,t_3)$.

\emph{Iteration 1.} $\Phi_S=\{(t_2,t_3)\}$ with payoffs $(2,4)$. Against $t_3$, the unsampled strategies of player~1 yield $\Pay^1(t_3,t_3)=7\ge2$, $\Pay^1(t_1,t_3)=-1$ and $\Pay^1(t_0,t_3)=0$; against $t_2$, those of player~2 yield $\Pay^2(t_2,t_2)=5\ge4$, $\Pay^2(t_2,t_1)=0$ and $\Pay^2(t_2,t_0)=0$. Subproblem~I therefore adds $t_3$ to $S^1$ and $t_2$ to $S^2$, which are also the maximizers of \cm\ (18). If subproblem~II is solved in this iteration as well, the profiles outside $S$ that satisfy \cm\ (21) are $(t_3,t_3)$, $(t_3,t_2)$ and $(t_2,t_2)$, of which only $(t_3,t_2)$ satisfies the literal reading of \cm\ (22); under either reading, subproblem~II adds no strategy other than $t_3$ and $t_2$.

\emph{Iteration 2.} $S=\{t_2,t_3\}\times\{t_2,t_3\}$. In the sampled game, $t_3$ strictly dominates $t_2$ for player~1 ($1>0$ and $7>2$), and the best response of player~2 to $t_3$ is $t_2$ ($1>-2$), so $\Phi_S=\{e_1\}$ with payoffs $(1,1)$. Against $t_2$, the unsampled strategies of player~1 yield $\Pay^1(t_1,t_2)=-1<1$ and $\Pay^1(t_0,t_2)=0<1$; against $t_3$, those of player~2 yield $\Pay^2(t_3,t_1)=0<1$ and $\Pay^2(t_3,t_0)=0<1$. Hence subproblem~I is empty. Consider a pure profile $(x^1,x^2)\notin S$. If $x^1=t_0$, \cm\ (21) fails for player~1, because $\Pay^1(t_3,x^2)\ge1>0$ for every $x^2$. If $x^1=t_1$, \cm\ (21) for player~1 requires $x^2=t_1$, because $\Pay^1(t_1,x^2)=-1<1\le\Pay^1(t_3,x^2)$ otherwise, and $(t_1,t_1)$ violates \cm\ (21) for player~2, because $\Pay^2(t_1,t_1)=3<4=\Pay^2(t_1,t_3)$. If $x^1\in S^1$, then $x^2\in\{t_0,t_1\}$, and \cm\ (21) fails for player~2, because $\Pay^2(x^1,t_0)=\Pay^2(x^1,t_1)=0$, whereas $\Pay^2(x^1,t_2)\ge1$. Hence $X_c=\emptyset$ under both readings, irrespective of the cuts and the reduction step.

Both termination criteria hold, and the algorithm returns $\Phi_S=\{e_1\}$.
\end{proof}

\begin{remark}\label{rem:robust}
(i) Example~\ref{ex:main} directly contradicts \cm-Theorem~1: at termination, $t_1\notin S^1$ lies in the support of $e_2$ and $e_3$, but no profile $(t_1,x^2)$ with $x^2\in X^2$ satisfies \cm\ (21). (ii) The outcome depends on the initialization, contrary to the claimed independence of the initialization. From the singleton sample $\{t_3\}\times\{t_1\}$, with payoffs $(1,0)$, subproblem~I adds $t_1$ to $S^1$, because $\Pay^1(t_1,t_1)=5\ge1$, and $t_2$ to $S^2$, because $\Pay^2(t_3,t_2)=1\ge0$ (keeping all solutions of \cm\ (19) also adds $t_2$ to $S^1$ and $t_0$ to $S^2$). The sample then contains the support of $e_2$, so $e_2$ is an equilibrium of every later sampled game by Proposition~\ref{prop:guarantee}(b) below, and it is returned under both readings of \cm\ (22) and both orders of the subproblems. (iii) Every inequality that determines the trace in the proof of Proposition~\ref{prop:main} is strict, and the game is nondegenerate, so the trace and the three equilibrium supports persist under sufficiently small perturbations of the parameters. Appendix~\ref{ec:example} gives the outcomes from all singleton initial samples, an explicit perturbation bound, 200 larger games built from Example~\ref{ex:main}, and a mixed-integer linear program that constructs examples of this kind.
\end{remark}

\subsection{A Missed Pure Equilibrium}

\cm-Theorem~2 also asserts that all pure equilibria are found. This fails under the order of \cm's Figure~1 and the literal reading of \cm\ (22), again from $x_{LB}$.

\begin{example}\label{ex:pure}
Let $I=\{1,2\}$, $v^1=(-5,-3)$, $c^{12}=(6,5)$, $v^2=(3,2)$ and $c^{21}=(-7,7)$. Player~1 profits only when both players select the same item; player~2 profits from either item when selecting it alone, loses when both select item 1, and gains most when both select item 2. The payoffs are
\begin{center}\vspace*{0.3\baselineskip}
\begin{tabular}{c|ccc}
 & $t_0$ & $t_1$ & $t_2$\\ \hline
$t_0$ & $(0,0)$ & $(0,3)$ & $(0,2)$\\
$t_1$ & $(-5,0)$ & $(1,-4)$ & $(-5,2)$\\
$t_2$ & $(-3,0)$ & $(-3,3)$ & $(2,9)$
\end{tabular}
\end{center}
\vspace{0.4\baselineskip}
The game is nondegenerate, and its equilibria are $(t_2,t_2)$, $\big(\tfrac67 t_0+\tfrac17 t_1,\ \tfrac56 t_1+\tfrac16 t_2\big)$ and $\big(\tfrac67 t_0+\tfrac17 t_2,\ \tfrac25 t_1+\tfrac35 t_2\big)$, with payoffs $(2,9)$, $(0,2)$ and $(0,3)$. Since $v^1<0$ and $v^2_1>v^2_2>0$, we have $x_{LB}=(t_0,t_1)$. In the first iteration, $\Phi_S=\{(t_0,t_1)\}$ with payoffs $(0,3)$, and subproblem~I adds only $t_1$ to $S^1$: $\Pay^1(t_1,t_1)=1\ge0>-3=\Pay^1(t_2,t_1)$, and $\Pay^2(t_0,t_2)=2$ and $\Pay^2(t_0,t_0)=0$ are below $3$. In the second iteration, $\Phi_S=\{(t_1,t_1)\}$ with payoffs $(1,-4)$, and subproblem~I adds $t_0$ and $t_2$ to $S^2$, because $\Pay^2(t_1,t_0)=0$ and $\Pay^2(t_1,t_2)=2$ are at least $-4$, whereas $\Pay^1(t_2,t_1)=-3<1$. In the third iteration, $S=\{t_0,t_1\}\times X^2$, the sampled game has the unique equilibrium $\big(\tfrac67 t_0+\tfrac17 t_1,\ \tfrac56 t_1+\tfrac16 t_2\big)$ with payoffs $(0,2)$, and subproblem~I is empty: player~2 has no unsampled strategy, and $t_2$ yields $-\frac{13}6<0$ to player~1. Under the literal reading of \cm\ (22), a candidate needs an unsampled strategy of player~2, so $X_c=\emptyset$ and the eSGM terminates. It misses the pure equilibrium $(t_2,t_2)$, which gives both players a strictly higher payoff than the returned equilibrium, and the mixed equilibrium with payoffs $(0,3)$. Appendix~\ref{ec:example} shows that the result is the same if subproblem~I keeps only a maximizer of \cm\ (18).
\end{example}

Under the relaxed reading of \cm\ (22), a candidate needs only one unsampled component; in the third iteration, $(t_2,t_2)$ qualifies because $t_2\notin S^1$, and it satisfies \cm\ (21) because it is a strict pure equilibrium, so it is sampled. If both subproblems are solved in every iteration, the eSGM finds all three equilibria of Example~\ref{ex:pure} under either reading. Proposition~\ref{prop:guarantee}(c) below shows that, under the relaxed reading, a pure equilibrium cannot be missed. The proof of \cm-Theorem~1 and the domain of the cut \cm\ (24) are consistent with the literal reading, whereas the proof of \cm-Theorem~2 argues that an unsampled strategy in the support of an equilibrium ``would satisfy (21) and (22)'', which suggests the relaxed reading. The failure of Example~\ref{ex:pure} is therefore specific to the literal reading and the order of \cm's Figure~1, whereas the failure of Example~\ref{ex:main} is not.

\subsection{Where the Argument Fails}

The proof of \cm-Theorem~1 considers a strategy $x_c^p\notin S^p$ in the support of an equilibrium $\varphi^*$ of the original game. It argues that $x_c^p$ must be a best response to some pure profile $\hat x_c^{-p}$ played with positive probability in $\varphi^*$, and that $\hat x_c^{-p}\notin S^{-p}$, because ``$\hat x_c^{-p}\in S^{-p}$ would imply $x_c^p\in S^p$ based on the prior sampling of best-responses''. It concludes that $(x_c^p,\hat x_c^{-p})$ satisfies \cm\ (21). The argument starts from a profile whose components are all unsampled; an equilibrium whose competitor part is sampled, such as $(t_2,t_2)$ in Example~\ref{ex:pure}, is covered only by the claim about prior sampling. Three steps of the argument are not valid.
\begin{enumerate}
\item[(G1)] Even for player $p$ alone, a strategy in the support of a mixed equilibrium need not be at least as good as every sampled strategy against any single pure profile of the competitors; it may be so only against a mixture. In Example~\ref{ex:main}, strategy $t_1$ of player~2 is used in $e_2$ and $e_3$, yet against every pure strategy of player~1 it is strictly worse than $t_2$ or $t_3$: $\Pay^2(t_0,t_1)=0<4=\Pay^2(t_0,t_3)$, $\Pay^2(t_1,t_1)=3<4=\Pay^2(t_1,t_3)$, $\Pay^2(t_2,t_1)=0<5=\Pay^2(t_2,t_2)$ and $\Pay^2(t_3,t_1)=0<1=\Pay^2(t_3,t_2)$. It is a best response only to mixtures, such as $\tfrac23 t_1+\tfrac13 t_3$ in $e_3$.
\item[(G2)] Subproblem~I generates best responses only to equilibria of the sampled game, not to every sampled competitor profile. Hence a sampled $\hat x_c^{-p}$ does not imply that the best responses to $\hat x_c^{-p}$ are sampled. A similar claim is used to justify the cuts \cm\ (24). Example~\ref{ex:pure} is an instance: for the pure equilibrium $(t_2,t_2)$, strategy $t_2$ of player~1 is a best response to $t_2\in S^2$ at termination, but it is not in $S^1$.
\item[(G3)] The support characterization \cm\ (20) concerns each player separately, but \cm\ (21) is imposed jointly for all players, while the proof argues only for player $p$. In Example~\ref{ex:main} at termination, $t_1$ is a best response of player~1 to $t_1$ of player~2, but $(t_1,t_1)$ violates \cm\ (21) for player~2.
\end{enumerate}

The next proposition considers two natural strengthenings that stay within the pure-profile logic of subproblems~I and~II, and shows that each of them fails in Example~\ref{ex:main}.

\begin{proposition}\label{prop:nopure}
In Example~\ref{ex:main}, let $S=\{t_2,t_3\}\times\{t_2,t_3\}$, the sample at which the eSGM terminates from $x_{LB}$, and $S'=\{t_1,t_2,t_3\}\times\{t_2,t_3\}$.
\begin{enumerate}
\item[(a)] For every player $p$, every mixed profile $\sigma^{-p}$ supported on $S^{-p}$, and every $x\in X^p\setminus S^p$, we have $\Pay^p(x,\sigma^{-p})<\max_{s\in S^p}\Pay^p(s,\sigma^{-p})$; and every pure profile outside $S$ violates \cm\ (21) for some player.
\item[(b)] Subproblem~I is empty at $S'$. Against every pure strategy of player~1, both $t_1$ and $t_0$ of player~2 yield strictly less than the better of $t_2$ and $t_3$, and against every pure strategy of player~2, $t_0$ of player~1 yields strictly less than $t_3$.
\end{enumerate}
Consequently, consider variants of the eSGM that are initialized with $S$ and stop when no strategy is added. A first variant, in which subproblem~I adds only strategies $x^p\notin S^p$ with $\Pay^p(x^p,\sigma^{-p})\ge\max_{s\in S^p}\Pay^p(s,\sigma^{-p})$ for some mixed profile $\sigma^{-p}$ supported on $S^{-p}$, and subproblem~II adds only components of pure profiles that satisfy \cm\ (21) for all players, with \cm\ (22) in either reading or removed, terminates with $\{e_1\}$. A second variant keeps subproblem~I of the eSGM and replaces \cm\ (21) and (22) by a per-player test: an unsampled strategy $x^p$ passes, and only $x^p$ is added, if $\Pay^p(x^p,x^{-p})\ge\Pay^p(s,x^{-p})$ for all $s\in S^p$ and some pure profile $x^{-p}\in X^{-p}$. This variant adds at most $t_1$ to $S^1$, terminates at $S$ or $S'$ with $\{e_1\}$, and never samples $t_1$ for player~2.
\end{proposition}

\begin{proof}
(a) For $\sigma^2$ supported on $\{t_2,t_3\}$, strategy $t_3$ of player~1 yields at least $1$, whereas $t_1$ yields $-1$ and $t_0$ yields $0$. For $\sigma^1$ supported on $\{t_2,t_3\}$, strategy $t_2$ of player~2 yields at least $1$, whereas $t_1$ and $t_0$ yield $0$. The second claim was verified in the proof of Proposition~\ref{prop:main}. (b) In the sampled game on $S'$, $t_3$ strictly dominates $t_1$ and $t_2$ for player~1, so $\Phi_{S'}=\{e_1\}$, and the unsampled strategies yield $\Pay^1(t_0,t_2)=0<1$, $\Pay^2(t_3,t_1)=0<1$ and $\Pay^2(t_3,t_0)=0<1$. The claim for $t_1$ of player~2 was verified in (G1); strategy $t_0$ of player~2 yields $0$, whereas the better of $t_2$ and $t_3$ yields at least $1$ against every pure strategy of player~1; and $t_0$ of player~1 yields $0<1\le\Pay^1(t_3,x^2)$ for every $x^2$. For the first variant, by (a) neither subproblem adds a strategy at $S$. For the second variant, subproblem~I of the eSGM is empty at $S$ and at $S'$, and by (b) the only unsampled strategy that can pass the test at $S$ is $t_1$ of player~1, a best response to $t_1$ of player~2 ($5>2>1$), while no unsampled strategy can pass it at $S'$.
\end{proof}

Proposition~\ref{prop:nopure}(a) implies that $S=\{t_2,t_3\}\times\{t_2,t_3\}$ is closed under rational behavior in the sense of \citet{BasuWeibull1991}. Such sets contain the support of at least one equilibrium but need not contain all of them, and $S$ does not: strategy $t_1$ of player~2 is a best response only to beliefs that put positive weight on both $t_1$ and $t_3$ of player~1, and $t_1$ of player~1 is not sampled. At $S$, a test can therefore detect $t_1$ for player~2 only if it considers beliefs that put weight on unsampled strategies of the competitor; the pricing problem of the next section does this. Not every pure-profile repair fails on Example~\ref{ex:main}: combining the two variants of Proposition~\ref{prop:nopure}, or letting the per-player test add all components of the tested profile, recovers $e_2$ and $e_3$. These repairs, however, have no completeness guarantee.

\subsection{What the eSGM Does Guarantee}\label{sec:guarantee}

Although completeness fails, the termination criteria of \cm\ yield an exact description of the returned set. For a sample $S$, let
\[
\Phi(S)=\{\,\varphi\in\Phi:\ \supp(\varphi^p)\subseteq S^p\ \text{for all } p\in N\,\}
\]
denote the set of equilibria of the original game that are supported on $S$.

\begin{proposition}\label{prop:guarantee}
Suppose that the eSGM terminates with the sample $S$ and that subproblems~I and~II are solved exactly.
\begin{enumerate}
\item[(a)] Every profile returned by the eSGM is a Nash equilibrium of the original game.
\item[(b)] $\Phi(S)\subseteq\Phi_S$. If the master problem returns all of $\Phi_S$, which is possible when $\Phi_S$ is finite, for instance for a nondegenerate two-player sampled game, then $\Phi_S=\Phi(S)$; that is, the eSGM returns exactly the equilibria of the original game whose supports are contained in the final sample.
\item[(c)] Under the relaxed reading of \cm\ (22), $\Phi(S)$ contains every pure Nash equilibrium of the original game.
\end{enumerate}
\end{proposition}

\begin{proof}
(a) Let $\varphi$ be a returned profile and $p\in N$. At termination $X^p_b=\emptyset$, which holds for both versions of subproblem~I only if no $x^p\in X^p\setminus S^p$ satisfies \cm\ (19), that is, $\Pay^p(x^p,\varphi^{-p})<\Pay^p(\varphi)$ for all $x^p\in X^p\setminus S^p$. Deviations within $S^p$ are not profitable because $\varphi$ is an equilibrium of the sampled game. Hence $\varphi\in\Phi$.

(b) If $\varphi\in\Phi$ is supported on $S$, then every deviation available in the sampled game is also available in the original game, so $\varphi$ is an equilibrium of the sampled game and $\varphi\in\Phi_S$. If the master problem returns all of $\Phi_S$, then $\Phi_S\subseteq\Phi(S)$ by (a).

(c) Let $x^*$ be a pure equilibrium of the original game with $x^*\notin S$. For every $p$, $x^{*p}$ is a best response to $x^{*-p}$ over $X^p\supseteq S^p$, so $x^*$ satisfies \cm\ (21), and $x^*\notin S$ is the relaxed reading of \cm\ (22). Then the candidate search \cm\ (23) is feasible, and since the cuts \cm\ (24) and (25) are added only after a solution is found and the reduction step does not empty $X_c$, we have $X_c\neq\emptyset$ in the last iteration, which contradicts termination. Hence $x^*\in S$, and $x^*\in\Phi(S)$.
\end{proof}

Proposition~\ref{prop:guarantee} is the correct counterpart of \cm-Theorem~2 for the eSGM as specified by \cm: the returned set is complete relative to the final sample, and the eSGM is complete if and only if the final sample contains the supports of all equilibria. If the master problem returns one equilibrium for each support, as MIP-Nash may do when $\Phi_S$ is infinite, then by~(a) and~(b) it returns exactly one element of $\Phi(S)$ for each support of an equilibrium in $\Phi(S)$.

\section{A Corrected Candidate Subproblem}\label{sec:fix}

\subsection{Belief-Based Pricing}

For a player $p$, a \emph{belief} is a probability distribution $\mu\in\Delta(X^{-p})$ on the competitors' pure profiles; under a belief, the competitors may be correlated. The expected payoff of $x\in X^p$ under $\mu$ is $\Pay^p(x,\mu)=\sum_{x^{-p}\in X^{-p}}\mu(x^{-p})\,\Pay^p(x,x^{-p})$, and we extend it linearly to mixed strategies of player $p$.

\begin{definition}\label{def:pricing}
Given a sample $S$, the \emph{pricing problem} $\textup{PR}^p(S)$ of player $p$ asks for $x\in X^p\setminus S^p$ and $\mu\in\Delta(X^{-p})$ such that
\begin{equation}\label{eq:pricing}
\Pay^p(x,\mu)\ \ge\ \Pay^p(s,\mu)\qquad \forall s\in S^p .
\end{equation}
\end{definition}

The pricing problem $\textup{PR}^p(S)$ depends on $S$ only through $S^p$. For a candidate $x_c$ with $x_c^p\notin S^p$, condition \cm\ (21) for player $p$ is \eqref{eq:pricing} with $x=x_c^p$ and $\mu$ the point mass on $x_c^{-p}$, and \cm\ (21) requires the same pure profile to satisfy this for all players simultaneously. The pricing problem removes both restrictions: it is solved separately for each player, and $\mu$ is an arbitrary belief over sampled and unsampled competitor strategies. In Example~\ref{ex:main} with $S=\{t_2,t_3\}\times\{t_2,t_3\}$, $x=t_1$ and the point mass on $t_1$ are feasible for $\textup{PR}^1(S)$, because $\Pay^1(t_1,t_1)=5$ exceeds $\Pay^1(t_2,t_1)=2$ and $\Pay^1(t_3,t_1)=1$, although $(t_1,t_1)$ violates \cm\ (21) for player~2. For player~2, $x=t_1$ and the belief $\mu=\tfrac12 t_1+\tfrac12 t_3$ on the strategies of player~1 are feasible for $\textup{PR}^2(S)$, because against $\mu$ the strategies $t_1$, $t_2$ and $t_3$ of player~2 yield $\tfrac32$, $1$ and $1$, although $t_1$ is not a best response of player~2 to any pure strategy of player~1.

The \emph{corrected eSGM} replaces subproblem~II and criterion \cm\ (27) as follows. If subproblem~I adds no strategy, then for every player $p$ whose pricing problem $\textup{PR}^p(S)$ is feasible, the strategy $x$ of one feasible solution is added to $S^p$. The algorithm terminates when no strategy is added. Algorithm~\ref{alg:fixed} summarizes the method.

\begin{algorithm}
\caption{Corrected eSGM}\label{alg:fixed}
\vskip6pt
\begin{algorithmic}[1]
\Require finite game, initial sample $S=\prod_p S^p$ with $S^p\neq\emptyset$ for all $p$
\Repeat
  \State compute $\Phi_S$ (master problem, MIP-Nash)
  \State \textit{Subproblem I:} add every $x^p\in X^p\setminus S^p$ with $\Pay^p(x^p,\varphi^{-p})\ge\Pay^p(\varphi)$ for some $\varphi\in\Phi_S$
  \If{no strategy was added}
    \State \textit{Pricing:} for each $p\in N$, if $\textup{PR}^p(S)$ has a solution $(x,\mu)$, add $x$ to $S^p$
  \EndIf
\Until{no strategy was added}
\State \Return $\Phi_S$
\end{algorithmic}
\end{algorithm}

\begin{theorem}\label{thm:fixed}
The corrected eSGM terminates after finitely many iterations. Moreover, for every sample $S$ such that $\textup{PR}^p(S)$ is infeasible for all $p\in N$, and in particular upon termination, $\Phi_S=\Phi$.
\end{theorem}

\begin{proof}
Every iteration that does not terminate adds at least one strategy to $S$, and $X$ is finite, so the algorithm terminates. Upon termination, the pricing step has found no solution, so $\textup{PR}^p(S)$ is infeasible for all $p$.

($\Phi_S\subseteq\Phi$.) Let $\varphi\in\Phi_S$, $p\in N$ and $x\in X^p\setminus S^p$. Since $\textup{PR}^p(S)$ is infeasible, the pair $(x,\mu)$ with $\mu=\prod_{q\neq p}\varphi^{q}$ violates \eqref{eq:pricing}, so there is $s\in S^p$ with $\Pay^p(x,\varphi^{-p})<\Pay^p(s,\varphi^{-p})\le\Pay^p(\varphi)$, where the last inequality holds because $\varphi$ is an equilibrium of the sampled game. Together with the equilibrium conditions within $S^p$, this shows that no player has a profitable deviation from $\varphi$ in $X^p$, so $\varphi\in\Phi$.

($\Phi\subseteq\Phi_S$.) Let $\varphi^*\in\Phi$, $p\in N$, and $x\in\supp(\varphi^{*p})$. Since $\varphi^*$ is an equilibrium, $x$ is a best response to $\varphi^{*-p}$, so $\Pay^p(x,\varphi^{*-p})\ge\Pay^p(s,\varphi^{*-p})$ for all $s\in S^p$. If $x\notin S^p$, then $x$ and $\mu=\prod_{q\neq p}\varphi^{*q}$ are feasible for $\textup{PR}^p(S)$, a contradiction. Hence $\supp(\varphi^{*p})\subseteq S^p$ for every $p$, so $\varphi^*$ is a mixed profile of the sampled game. Because every deviation available in the sampled game is also available in the original game, $\varphi^*\in\Phi_S$.
\end{proof}

\begin{remark}\label{rem:pricingonly}
The certificate in Theorem~\ref{thm:fixed} is infeasibility of the pricing problems alone; subproblem~I is not needed for correctness and only serves to add useful strategies early. Theorem~\ref{thm:fixed} is a statement about the sets $\Phi_S$ and $\Phi$, so it also holds for degenerate games, in which these sets may be infinite; whatever representation of $\Phi_S$ the master problem returns, for instance one equilibrium per support, then represents $\Phi$ in the same way. The master problem needs to enumerate $\Phi_S$ completely only once the pricing problems are infeasible. For the same reason, every selection criterion that is defined on the set of equilibria can be evaluated on the sampled game: a function $F$ of mixed profiles has the same supremum and the same maximizers over $\Phi_S$ as over $\Phi$. In particular, a welfare-maximizing equilibrium of the sampled game is a welfare-maximizing equilibrium of the original game, and the equilibria that are not Pareto-dominated by another equilibrium coincide in the two games. Such criteria have to be evaluated over $\Phi_S$ itself, for instance by an objective in the master problem, not only over one representative for each support.
\end{remark}

Infeasibility of the pricing problem has a classical interpretation in terms of dominance. A strategy is a best response to no belief if and only if it is strictly dominated by a mixed strategy (\citealp[Appendix~B, Lemma~3, p.~1048]{Pearce1984}; \citealp[Lemma~60.1]{OsborneRubinstein1994}). For more than two players, this requires beliefs under which the competitors may correlate, as \citet{Pearce1984} notes in the paragraph preceding the lemma. We apply the lemma, for each $x\in X^p\setminus S^p$, to the game in which player $p$ chooses from $S^p\cup\{x\}$; a mixed strategy that strictly dominates $x$ can be taken to put no weight on $x$. Hence $\textup{PR}^p(S)$ is infeasible if and only if every $x\in X^p\setminus S^p$ is strictly dominated by a mixture of sampled strategies, that is, there is $\sigma\in\Delta(S^p)$ with $\sum_{s\in S^p}\sigma_s\Pay^p(s,x^{-p})>\Pay^p(x,x^{-p})$ for all $x^{-p}\in X^{-p}$.

For a player $p$, let $U^p$ denote the set of strategies in $X^p$ that are not strictly dominated by a mixed strategy of player $p$ in the original game.

\begin{proposition}\label{prop:undominated}
$\textup{PR}^p(S)$ is infeasible if and only if $U^p\subseteq S^p$.
\end{proposition}

\begin{proof}
If $\textup{PR}^p(S)$ is infeasible, then by the dominance characterization above every $x\in X^p\setminus S^p$ is strictly dominated, so $U^p\subseteq S^p$. Conversely, let $U^p\subseteq S^p$, $x\in X^p\setminus S^p$ and $\mu\in\Delta(X^{-p})$. Since $x\notin U^p$, some mixed strategy $\sigma$ of player $p$ satisfies $\Pay^p(\sigma,\mu)>\Pay^p(x,\mu)$. Let $b\in X^p$ be a best response to $\mu$. Then $b$ is not strictly dominated, because a mixed strategy that strictly dominates $b$ would contain in its support a pure strategy that yields more than $b$ against $\mu$. Hence $b\in U^p\subseteq S^p$ and $\Pay^p(b,\mu)\ge\Pay^p(\sigma,\mu)>\Pay^p(x,\mu)$, so $(x,\mu)$ is not feasible.
\end{proof}

The corrected eSGM therefore stops exactly when the sample contains every strategy that is not strictly dominated by a mixed strategy. Theorem~\ref{thm:fixed} thus rests on the familiar fact that strictly dominated strategies are never used in an equilibrium. The certificate is sufficient but not necessary: strategies in $U^p$ are sampled even if no equilibrium uses them. In an explicit game, whether a single strategy is strictly dominated by a mixed strategy can be decided by a linear program \citep[Proposition~1]{ConitzerSandholm2005}. The pricing problem checks this condition for all unsampled strategies at once by optimizing over $X^p\setminus S^p$, which matters when $X^p$ cannot be enumerated.

Theorem~\ref{thm:fixed} remains valid if $\mu$ in \eqref{eq:pricing} is restricted to product distributions, because its proof uses only product beliefs, or if $x$ is required to be a best response to $\mu$ over $X^p$, which does not change feasibility: if $(x,\mu)$ is feasible and $b$ is a best response to $\mu$, then $(b,\mu)$ is feasible if $b\notin S^p$, and $x$ is itself a best response otherwise. For $n\ge3$, however, product beliefs can make the pricing problem infeasible at samples that do not contain $U^p$, because a strategy can be a best response to a correlated belief but to no product belief \citep[p.~1035]{Pearce1984}; \citet[Figure~58.1]{OsborneRubinstein1994} give an example.

\subsection{Pricing in Terms of Features of the Competitors' Decisions}\label{sec:affine}

The pricing problem optimizes over beliefs on the exponentially large set $X^{-p}$, but a solution never needs many competitor profiles. Fix $x\in X^p\setminus S^p$ and let $P\subseteq\mathbb{R}^{S^p}$ be the convex hull of the vectors $d(x^{-p})=\big(\Pay^p(x,x^{-p})-\Pay^p(s,x^{-p})\big)_{s\in S^p}$, $x^{-p}\in X^{-p}$. A belief satisfies \eqref{eq:pricing} for $x$ if and only if its expected vector $z\in P$ is nonnegative. If $P$ is full-dimensional, moving $z$ in the direction of the all-ones vector until it reaches the boundary of $P$ gives a nonnegative point on a proper face; Carath\'eodory's theorem \citep[Theorem~17.1]{Rockafellar1970}, applied in that face or, otherwise, in the affine hull of $P$, writes it as a convex combination of at most $|S^p|$ vectors $d(x^{-p})$. Hence, if $\textup{PR}^p(S)$ is feasible, it has a solution whose belief is supported on at most $|S^p|$ competitor profiles; finding these profiles is the difficult part. In the games of \cm, payoffs depend on the competitors' profile only through a few features, and beliefs enter the pricing problem only through the expected features.

\begin{proposition}\label{prop:features}
Let $p\in N$, and suppose that there are a map $\phi:X^{-p}\to\mathbb{R}^K$ and functions $f^p:X^p\to\mathbb{R}$ and $g^p:X^p\to\mathbb{R}^K$ such that $\Pay^p(x,x^{-p})=f^p(x)+g^p(x)^\top\phi(x^{-p})$ for all $x\in X^p$ and $x^{-p}\in X^{-p}$. Then $\textup{PR}^p(S)$ is feasible if and only if there exist $x\in X^p\setminus S^p$ and $m\in\conv\phi(X^{-p})$ such that, for all $s\in S^p$,
\begin{equation}\label{eq:pricing-feature}
f^p(x)+g^p(x)^\top m\ \ge\ f^p(s)+g^p(s)^\top m .
\end{equation}
If $\conv\phi(X^{-p})$ is replaced by any set $M\supseteq\conv\phi(X^{-p})$, then infeasibility of the relaxed system still certifies infeasibility of $\textup{PR}^p(S)$, and Theorem~\ref{thm:fixed} continues to hold if the pricing step adds the strategy $x$ of a feasible solution of the relaxed system.
\end{proposition}

\begin{proof}
For every belief $\mu$, $\Pay^p(x,\mu)=f^p(x)+g^p(x)^\top\mathbb{E}_\mu[\phi]$ and $\mathbb{E}_\mu[\phi]\in\conv\phi(X^{-p})$. Conversely, every point of $\conv\phi(X^{-p})$ is a convex combination of finitely many points $\phi(x^{-p})$, and the belief that puts these weights on the corresponding profiles has this point as its expected feature vector. The relaxation only enlarges the feasible set, and every strategy it adds is unsampled, so the algorithm still terminates, and upon termination $\textup{PR}^p(S)$ is infeasible for all $p$.
\end{proof}

Such a map always exists, for instance the indicator vector of the competitors' profile; Proposition~\ref{prop:features} is useful when $\conv\phi(X^{-p})$ has a compact description or outer approximation. The simplest case is a payoff that is jointly affine in the competitors' decision vectors; then their means suffice, even under correlated beliefs.

\begin{corollary}\label{cor:ipg}
Suppose that each $X^q$ is a finite subset of $\mathbb{R}^{d_q}$ and that $\Pay^p(x,x^{-p})=f^p(x)+\sum_{q\neq p}g^{pq}(x)^\top x^q$ for all $x\in X^p$ and $x^{-p}\in X^{-p}$. Then $\textup{PR}^p(S)$ is feasible if and only if there exist $x\in X^p\setminus S^p$ and $\bar y^q\in\conv(X^q)$, $q\neq p$, such that for all $s\in S^p$
\begin{equation}\label{eq:pricing-mean}
f^p(x)+\textstyle\sum_{q\neq p}g^{pq}(x)^\top\bar y^q\ \ge\ f^p(s)+\sum_{q\neq p}g^{pq}(s)^\top\bar y^q .
\end{equation}
If $\conv(X^q)$ is replaced by any set $P^q\supseteq\conv(X^q)$, such as the linear programming relaxation of a formulation of $X^q$, then infeasibility of the relaxed system still certifies infeasibility of $\textup{PR}^p(S)$, and Theorem~\ref{thm:fixed} continues to hold.
\end{corollary}

\begin{proof}
Apply Proposition~\ref{prop:features} with $\phi(x^{-p})=(x^q)_{q\neq p}$; the convex hull of $\prod_{q\neq p}X^q$ is $\prod_{q\neq p}\conv(X^q)$.
\end{proof}

The knapsack game of \cm\ (their Section~3.1), with payoff $\Pay^p(x^p,x^{-p})=\sum_{i\in I}v^p_ix^p_i+\sum_{q\neq p}\sum_{i\in I}c^{pq}_i x^p_ix^q_i$ and $X^p$ the set of binary vectors satisfying the budget constraint \cm\ (49), satisfies the hypothesis of Corollary~\ref{cor:ipg} with $f^p(x)=\sum_i v_i^px_i$ and $g^{pq}(x)_i=c^{pq}_ix_i$. For this game, the relaxed system with $P^q$ the linear programming relaxation of $X^q$ is a mixed-integer linear program. The variables are $x\in X^p$ (binary), $\bar y^q\in P^q\subseteq[0,1]^I$ for $q\neq p$, and $z^q_i=x_i\bar y^q_i$, which is linearized exactly by the McCormick inequalities $z^q_i\le x_i$, $z^q_i\le\bar y^q_i$, $z^q_i\ge\bar y^q_i-(1-x_i)$, $z^q_i\ge0$ \citep{McCormick1976}, because $x$ is binary. The constraints are, for all $s\in S^p$,
\[
\begin{aligned}
&\textstyle\sum_{i}v^p_ix_i+\sum_{q\neq p}\sum_i c^{pq}_i z^q_i\\
&\qquad\ge\ \textstyle\sum_i v^p_is_i+\sum_{q\neq p}\sum_i c^{pq}_is_i\,\bar y^q_i,\\
&\textstyle\sum_{i:s_i=1}(1-x_i)+\sum_{i:s_i=0}x_i\ \ge\ 1,
\end{aligned}
\]
where the second family consists of no-good cuts that enforce $x\notin S^p$. The model has $|I|$ binary variables, $2(n-1)|I|$ continuous variables, and $O(|S^p|+n|I|)$ constraints. The same construction applies whenever each $X^p$ is a set of binary vectors described by linear inequalities, $f^p$ and $g^{pq}$ are affine, and each $P^q$ is a bounded polyhedron containing $\conv(X^q)$, because every product of a binary variable with a bounded continuous variable is linearized exactly by McCormick inequalities. Replacing $P^q$ by $\conv(X^q)$, for instance through the pseudo-polynomial extended formulation of the knapsack polytope given by its dynamic programming network, gives the exact pricing problem at a higher cost.

\paragraph{Lot-sizing games.} In the competitive lot-sizing game of \cm\ (Section~EC.5 of their e-companion), the payoff of player $p$ in period $t$ depends only on each player's last setup period at or before $t$, or on its absence, so it is affine in the indicators of the competitors' joint state in each period. These states are the nodes of a layered network whose paths are the competitors' joint schedules; its flow polytope is integral, so $\conv\phi(X^{-p})$ is the set of node throughputs of unit flows, and Proposition~\ref{prop:features} gives an exact mixed-integer linear pricing problem, of polynomial size for a fixed number of players (Appendix~\ref{ec:lotsizing}). On two-player games from the generator of \cm, the corrected eSGM solved all games with $T=10$ and $T=20$ periods, but none with $T=50$ within 1{,}800 seconds.

\paragraph{Facility location games.} In the facility location and design game of \cm\ (their Section~3.2), each customer's contribution to the payoff depends on the competitor only through the competitor's total attraction for that customer. The distributions of these attractions are thus features; they are coupled through shared facilities and budgets, and relaxing this coupling gives a sound but conservative pricing problem (Appendix~\ref{ec:lotsizing}).

\subsection{Why a Sound Certificate Must Be Conservative}\label{sec:conservative}

The following facts explain why, unless P = NP, no termination test that can be decided in polynomial time accepts exactly the samples $S$ with $\Phi_S=\Phi$. \citet[Theorem~1 and the discussion following it]{ConitzerSandholm2008} construct, for every Boolean formula $\psi$ in conjunctive normal form, a symmetric two-player game $G(\psi)$ with a pure strategy $f$ such that $(f,f)$ is always a Nash equilibrium and is the only one if and only if $\psi$ is unsatisfiable; this yields their Corollary~2, the NP-completeness of deciding whether a game has more than one Nash equilibrium \citep[see also][]{GilboaZemel1989}. For the singleton sample $S=\{f\}\times\{f\}$ we have $\Phi_S=\{(f,f)\}$, and $S$ contains the supports of all equilibria if and only if $\psi$ is unsatisfiable. Deciding whether a given sample already contains the supports of all equilibria is therefore coNP-hard, even for explicit two-player games and singleton samples. For two-player games it is coNP-complete, because an equilibrium whose support is not contained in $S$ can be certified by its supports and a linear program. We call a termination test \emph{sound} if it accepts a sample $S$ only if $\Phi_S=\Phi$; in the reduction above $\Phi_S\subseteq\Phi$, so this is the same as $S$ containing the supports of all equilibria. Consequently, unless P = NP, every sound termination test that runs in time polynomial in the size of an explicit game rejects some samples $S$ with $\Phi_S=\Phi$, on some games and already for singleton samples. On such games, the algorithm samples more strategies than necessary. The pricing certificate is of this kind: for explicit games, $\textup{PR}^p(S)$ amounts to one linear feasibility problem for each $x\in X^p\setminus S^p$.

\section{Computational Illustration}\label{sec:num}

We implemented the eSGM of \cm\ for two-player knapsack games whose action sets can be enumerated. Subproblem~I adds every $x^p\notin S^p$ that satisfies \cm\ (19) for some equilibrium of the sampled game. Whether such an equilibrium exists is decided by a mixed-integer feasibility problem based on the MIP-Nash formulation, not only for the equilibria listed by the master problem; this matters because knapsack games are often degenerate, so that $\Phi_S$ can be infinite. Subproblem~II collects all profiles that satisfy \cm\ (21) and (22), under the literal and the relaxed reading, with the subproblems solved either in the order of \cm's Figure~1 or both in every iteration. Because trajectories depend on which strategies are added, the miss rates of other implementations may differ (Appendix~\ref{ec:small}). We also implemented the corrected eSGM of Algorithm~\ref{alg:fixed}, with $\textup{PR}^p(S)$ solved by one linear feasibility problem for each unsampled strategy. All extreme equilibria of each game were computed in exact arithmetic with lrsnash \citep{AvisRosenbergSavaniVonStengel2010}. Since every equilibrium of a two-player game lies in the convex hull of extreme equilibria whose supports are contained in its own \citep[Propositions~3 and~4]{AvisRosenbergSavaniVonStengel2010}, a method misses an equilibrium if and only if the support of some extreme equilibrium is not contained in its final sample.

We generated two classes of games, with 500 games for each size. In both classes, $v$ and $c$ are drawn uniformly from $[-100,100]\cap\mathbb{Z}$ as in \cm, and the eSGM starts from $x_{LB}$. The first class follows the generator of \cm\ (their Section~3.1.2): $w$ is drawn uniformly from $[0,100]\cap\mathbb{Z}$ and $W^p=\lfloor\frac{m}{11}\sum_iw^p_i\rfloor$, for $|I|\in\{3,4,5\}$; \cm\ use the instance number $m\in\{0,\dots,9\}$ of their 10 instances per setup, whereas we draw $m$ uniformly from $\{1,\dots,9\}$, excluding the zero budget. The second class consists of games as in Section~\ref{sec:cex}, with $w^p_i=1$ and $W^p=1$, so that the budget admits any single item but no two, for $|I|\in\{3,\dots,8\}$. Table~\ref{tab:num} reports misses and final sample sizes; the fraction of strategies used in at least one equilibrium is a lower bound on the final sample size of any exact method.

\begin{table}[htbp]
\centering
\caption{Missed Equilibria and Final Sample Size on Random Knapsack Games (500 Games per Row)\label{tab:num}}
\setlength{\tabcolsep}{5pt}
\begin{tabular}{@{}lrrrrrrrrrr@{}}
\toprule
 & & & & \multicolumn{3}{c}{Games with a missed NE} & \multicolumn{4}{c}{Average fraction of $|X|$}\\\cmidrule(lr){5-7}\cmidrule(lr){8-11}
Class & $|I|$ & $|X|$ & \shortstack[r]{Games with\\$\ge2$ NE} & Literal & Relaxed & Every it. & eSGM & Corrected & $U$ & Used in NE\\
\midrule
\cm & 3 & 7.4 & 28 & 0 & 0 & 1 & 0.42 & 0.46 & 0.45 & 0.38\\
\cm & 4 & 14.6 & 46 & 3 & 0 & 1 & 0.29 & 0.34 & 0.32 & 0.24\\
\cm & 5 & 29.0 & 55 & 3 & 2 & 1 & 0.21 & 0.26 & 0.22 & 0.16\\
Single & 3 & 8.0 & 49 & 1 & 0 & 0 & 0.34 & 0.43 & 0.40 & 0.29\\
Single & 4 & 10.0 & 56 & 4 & 0 & 2 & 0.28 & 0.39 & 0.36 & 0.24\\
Single & 5 & 12.0 & 55 & 5 & 1 & 1 & 0.24 & 0.34 & 0.31 & 0.20\\
Single & 6 & 14.0 & 76 & 10 & 0 & 2 & 0.21 & 0.32 & 0.29 & 0.18\\
Single & 7 & 16.0 & 67 & 1 & 0 & 0 & 0.18 & 0.30 & 0.27 & 0.15\\
Single & 8 & 18.0 & 75 & 4 & 0 & 1 & 0.17 & 0.28 & 0.25 & 0.14\\
\bottomrule
\end{tabular}
\par\smallskip
\begin{minipage}{\linewidth}\footnotesize NE: Nash equilibria. \cm\ refers to the instance generator of \cm; Single refers to budgets that admit any single item but no two. $|X|$ is the average of $|X^1|+|X^2|$. In the last four columns, eSGM (literal reading) and Corrected give $(|S^1|+|S^2|)/(|X^1|+|X^2|)$ at termination, $U$ gives $(|U^1|+|U^2|)/(|X^1|+|X^2|)$, and Used in NE gives the fraction of strategies used in at least one equilibrium. Literal and Relaxed refer to the two readings of \cm\ (22) with the subproblems solved in the order of \cm's Figure~1; Every it.\ refers to solving both subproblems in every iteration, in which case the two readings gave identical results. The corrected eSGM of Algorithm~\ref{alg:fixed} missed no equilibrium.\end{minipage}

\end{table}

Most of these small random games have a unique equilibrium, which every version of the eSGM finds because it is sound and returns at least one equilibrium. Among the games with more than one equilibrium, the eSGM missed at least one equilibrium in up to 13\% of the games under the literal reading of \cm\ (22), in up to 4\% under the relaxed reading, and in up to 4\% if both subproblems are solved in every iteration. In 27 of the 31 games with a miss under the literal reading, the missed equilibria include a pure one. Under the relaxed reading no pure equilibrium was missed, as guaranteed by Proposition~\ref{prop:guarantee}(c), and none was missed in these runs when both subproblems were solved in every iteration. The corrected eSGM found all equilibria in every game, as guaranteed by Theorem~\ref{thm:fixed}, and no method returned a profile that is not an equilibrium. By Proposition~\ref{prop:undominated}, the final sample of the corrected eSGM contains $U^1$ and $U^2$, and it coincides with them in 56\% to 89\% of the games of each row (Appendix~\ref{ec:small}). On random nondegenerate bimatrix games, the eSGM missed equilibria far more often (Appendix~\ref{ec:small}).

\paragraph{Larger games from the generator of \cm.} We also applied both methods to two-player knapsack games from the generator of \cm\ with $|I|\in\{10,15,20,25,30\}$ and one game for each $m\in\{1,\dots,9\}$, without enumerating the action sets; \cm\ report two-player games with $|I|\in\{20,40,60\}$. The corrected eSGM uses pricing only (Remark~\ref{rem:pricingonly}) with the relaxation of Corollary~\ref{cor:ipg}, where $P^q$ is the linear programming relaxation of $X^q$. Both methods use the same master problem, which returns one equilibrium for each support admitting an equilibrium in which every positive probability is at least $10^{-6}$, and every returned profile was certified as an equilibrium of the original game by best-response mixed-integer programs over $X^p$. Appendix~\ref{ec:cmsize} gives the details and the results for each game (Table~\ref{tab:ec-cmsize}).

\begin{table}[htbp]
\centering
\caption{Knapsack Games from the Generator of \cm, One Game for Each $m\in\{1,\dots,9\}$\label{tab:cmsize}}
\begin{tabular}{@{}rrrrrrrrr@{}}
\toprule
 & & & & & \multicolumn{2}{c}{Final $|S^1|+|S^2|$} & \multicolumn{2}{c}{Time (s), median (max)}\\\cmidrule(lr){6-7}\cmidrule(lr){8-9}
$|I|$ & Solved & $\ge2$ NE & \shortstack[r]{Games\\with a miss} & \shortstack[r]{Missed\\/ all NE} & eSGM & Corrected & eSGM & Corrected\\
\midrule
10 & 9 & 4 & 0 & 0/17 & 4.1 & 11.4 & 0.1 (0.2) & 0.5 (0.6)\\
15 & 9 & 5 & 0 & 0/2{,}989 & 8.9 & 53.8 & 0.3 (679) & 0.8 (656)\\
20 & 9 & 3 & 1 & 30/59 & 8.6 & 75.3 & 0.1 (4.2) & 1.2 (10.1)\\
25 & 9 & 8 & 1 & 4/79 & 22.6 & 293.0 & 2.2 (14.0) & 2.4 (530)\\
30 & 5 & 4 & 1 & 4/22 & 57.4 & 329.2 & 1.0 (50.6) & 17.5 (279)\\
\bottomrule
\end{tabular}
\par\smallskip
\begin{minipage}{\linewidth}\footnotesize Corrected: the pricing-only corrected eSGM of Appendix~\ref{ec:cmsize}. Solved: games solved by the corrected eSGM within the time limit of 1{,}800 seconds; the other columns refer to these games. NE (Nash equilibria) are counted by their supports. Missed / all NE: equilibrium supports not contained in the final sample of the eSGM, and all equilibrium supports, summed over the solved games; the game with $|I|=15$ and $m=9$ has 2{,}655 equilibrium supports. eSGM columns refer to the literal reading of \cm\ (22); the relaxed reading found the same equilibrium supports in every game.\end{minipage}

\end{table}

In three games, under both readings of \cm\ (22), the eSGM terminated with a sample that misses equilibria (Table~\ref{tab:cmsize}): it returned 3 of 33 equilibrium supports for $|I|=20$ and $m=4$, 5 of 9 for $|I|=25$ and $m=5$, and a unique equilibrium for $|I|=30$ and $m=2$, where equilibria exist on 5 distinct supports. All missed equilibria are mixed. The certificate comes at a price. The final sample of the corrected eSGM, which contains every strategy that is not strictly dominated (Proposition~\ref{prop:undominated}), is on average 2.8 to 13 times larger than that of the eSGM, and the corrected eSGM reached the time limit in four games with $|I|=30$ (the eSGM in one of them). In its present form, the certificate therefore does not scale to the largest games studied by \cm.

\section{Consequences and Concluding Remarks}\label{sec:conc}

The equilibrium selection procedure of \cm\ (their Section~2.3) assumes that the final sample contains the supports of all equilibria, and their Pareto-optimal and welfare-maximizing variants (eSGM-PO and eSGM-WM, their Section~2.4) only add conditions to \cm\ (21) and (22), so all of them inherit the gap. In Example~\ref{ex:main}, $e_3$ is the unique Pareto-optimal and welfare-maximizing equilibrium, yet both variants, initialized with $x_{LB}$, terminate with $\{e_1\}$: along the trace of Proposition~\ref{prop:main}, each sampled game has a unique equilibrium, and in the second iteration no pure profile outside $S$ satisfies \cm\ (21). With the corrected certificate, no such variant is needed: by Remark~\ref{rem:pricingonly}, it suffices to price until Theorem~\ref{thm:fixed} applies and then to solve the master problem once with the objective \cm\ (47), which on Example~\ref{ex:main} returns $e_3$. The numbers of equilibria reported by \cm\ should be read as lower bounds unless completeness is certified by other means; we have not shown that any specific numerical result of \cm\ is incorrect. Tighter certificates, for instance based on iterated strict dominance once subproblem~I is empty, are a natural direction for further research. The repository \url{https://github.com/HyunwooLee0429/esgm-correction} contains the code and data for all computations.


\bigskip
\noindent\textbf{Acknowledgments.} Use of generative artificial intelligence: The authors used Claude (Anthropic) and ChatGPT and Codex (OpenAI) to edit text, to explore proofs and examples, to write and review code, and to audit the manuscript for errors. The human authors examined and verified the mathematical arguments and the references, and take full responsibility for the content of the manuscript.



\clearpage
\ecompanionsection{Larger Games from the Generator of \cm}\label{ec:cmsize}

This section gives the implementation details and the results for each game of Table~\ref{tab:cmsize} (Table~\ref{tab:ec-cmsize}).

\paragraph{Games.} For $|I|\in\{10,15,20,25,30\}$ and $m\in\{1,\dots,9\}$ we generated one two-player knapsack game as in \cm\ (their Section~3.1.2): $v^p_i$ and $c^{pq}_i$ uniform on $[-100,100]\cap\mathbb{Z}$, $w^p_i$ uniform on $[0,100]\cap\mathbb{Z}$, and $W^p=\lfloor\frac{m}{11}\sum_iw^p_i\rfloor$. The random seed of game $(|I|,m)$ is $1000|I|+m$.

\paragraph{eSGM.} The initial sample is $x_{LB}$, the best response of each player to the competitor playing the zero vector. Subproblem~I adds, for each equilibrium returned by the master problem and each player, a maximizer of \cm\ (18) subject to \cm\ (19) over $X^p\setminus S^p$, computed by a mixed-integer program. Subproblem~II is called only when subproblem~I adds no strategy, as in \cm's Figure~1. It solves \cm\ (23) with the cuts \cm\ (24) and (25) once with each player as the optimized player $\hat p$, under the literal or the relaxed reading of \cm\ (22), and adds the components of every candidate found; the reduction step is not applied. In subproblem~I, the sample grows within an iteration, so a strategy added for one equilibrium is not added again for the next. The eSGM terminates when neither subproblem adds a strategy. Subproblems~I and~II are solved by our implementation of these formulations.

\paragraph{Corrected eSGM.} The corrected eSGM uses pricing only (Remark~\ref{rem:pricingonly}). The initial sample consists of $x_{LB}$ and of best responses to 2{,}000 random beliefs; each belief is a random convex combination of at most three pure strategies of the competitor, drawn from best responses to random payoff vectors. For each player $p$, the relaxation of Corollary~\ref{cor:ipg} with $P^q$ the linear programming relaxation of $X^q$ is solved as one mixed-integer program that maximizes $t$ subject to $x\in X^p$, $\bar y^q\in P^q$, the McCormick inequalities, the no-good cuts for $S^p$, and $\sum_iv^p_ix_i+\sum_ic^{pq}_iz^q_i-\sum_iv^p_is_i-\sum_ic^{pq}_is_i\bar y^q_i\ge t$ for all $s\in S^p$. The relaxed system is infeasible if and only if the optimal value is negative, which certifies that $\textup{PR}^p(S)$ is infeasible; we declare infeasibility when the optimal value is below $-10^{-7}$, and a time limit in the pricing problem ends the run. Otherwise, a best response $b$ to $\bar y^q$ over $X^p$ is added to $S^p$ if $b\notin S^p$, and the priced strategy $x$ is added otherwise. The model is kept between calls and extended by one no-good cut and one constraint for each new strategy. Each new strategy of player $p$ leaves the pricing problem of the competitor unchanged, because $\textup{PR}^q(S)$ depends on $S$ only through $S^q$, so the players are priced one after the other. The master problem is solved once, after the pricing problems of both players are infeasible.

\paragraph{Master problem.} Both methods use the same master problem. It first removes, iteratively, the strategies of the sampled bimatrix game that are strictly dominated by a mixed strategy, by one linear program for each strategy \citep{ConitzerSandholm2005}, solved with HiGHS through SciPy and a dominance margin of $10^{-7}$; this does not change the set of equilibria of the sampled game. It then solves the MIP-Nash formulation of \citet{SandholmGilpinConitzer2005} on the remaining game, with the complementarity conditions written as indicator constraints, with $\varphi^p_s\le1-b^p_s$ and the additional constraints $\varphi^p_s\ge\epsilon(1-b^p_s)$, $\epsilon=10^{-6}$, so that $b^p_s=0$ if and only if $s$ is played. After each solution with binary vector $\hat b$, the cut $\sum_{p,s:\hat b^p_s=0}b^p_s+\sum_{p,s:\hat b^p_s=1}(1-b^p_s)\ge1$ excludes exactly the support just found. The master problem therefore returns one equilibrium for each support of an equilibrium of the sampled game whose probabilities are at least $\epsilon$. A cut of the form $\sum_{p,s:\hat b^p_s=0}b^p_s\ge1$ would also exclude every equilibrium whose support contains the one just found, and an enumeration with such cuts can miss equilibria even of nondegenerate sampled games; in Example~\ref{ex:main}, the support of $e_2$ contains that of $e_1$.

\paragraph{Certification and counting.} For every returned profile $\varphi$ and every player $p$, we solved $\max_{x\in X^p}\Pay^p(x,\varphi^{-p})$ by a mixed-integer program over the full action set and computed the regret $\max_{x\in X^p}\Pay^p(x,\varphi^{-p})-\Pay^p(\varphi)$. All returned profiles of all methods had computed regret at most $10^{-11}$, well within the tolerances of the best-response problems. Equilibria are counted by their supports; different supports give different profiles. For a game solved by the corrected eSGM, an equilibrium support found by the corrected eSGM is missed by the eSGM if it is not contained in the final sample of the eSGM. By Proposition~\ref{prop:guarantee}, the eSGM returns exactly the equilibria whose supports are contained in its final sample, so, for supports with all probabilities at least $\epsilon$, its number of equilibrium supports and the number of missed supports add up to that of the corrected eSGM.

\paragraph{Validation on small games.} We also ran the corrected eSGM and its welfare-maximizing counterpart, with 50 instead of 2{,}000 random beliefs in the initial sample, on 210 two-player knapsack games whose action sets can be enumerated: 30 games from the generator of \cm\ for each $|I|\in\{3,\dots,7\}$, each with a random instance number, and 60 games with five items, a unit budget, and integer coefficients drawn uniformly from $\{-100,\dots,100\}$. As a reference, we computed all extreme equilibria of each full game in exact rational arithmetic, after iterated elimination of strictly dominated strategies, by enumerating the vertices of the best-response polytopes \citep{AvisRosenbergSavaniVonStengel2010}. In every game the corrected eSGM terminated, every returned profile was certified as above, and the final sample contained the supports of all extreme equilibria, and hence of all equilibria. The welfare-maximizing counterpart of Section~\ref{sec:conc} solves the master problem once, after the pricing problems are infeasible, with the objective of \cm\ (47) and without the constraints $\varphi^p_s\ge\epsilon(1-b^p_s)$, which serve only the enumeration by supports. In all 210 games, the total payoff of the equilibrium it returned equaled the largest total payoff over the extreme equilibria. For two players this is the largest total payoff over all equilibria: the set of equilibria is a finite union of products of two polytopes whose vertices are extreme equilibria \citep[Propositions~3 and~4]{AvisRosenbergSavaniVonStengel2010}, and the total payoff is bilinear, so on each product it is maximized at a pair of vertices. On Example~\ref{ex:main} the method returns $e_3$.

\paragraph{Computing environment.} All computations were run on a computer with an Intel Core i9-13900F processor under Windows, with Python 3.11 and Gurobi 13.0.0; for the games of this section, eight games were run in parallel. All Gurobi models were solved with one thread and feasibility and integrality tolerances $10^{-9}$. The time limit of 1{,}800 seconds per method and game is checked between steps, so a run can exceed it, here by at most 42 seconds. The code uses Python, NumPy, SciPy and Gurobi only. The final sample of the eSGM can depend on which of several optimal solutions of subproblems~I and~II the solver returns: in a second run on another computer with a different Gurobi version, the final samples of the eSGM differed in several games, whereas in all games generated identically and solved by both runs the equilibrium supports found, the missed supports, and the results of the corrected eSGM were the same.

\begin{table}[htbp]
\centering
\caption{Results for Each Game of Table~\ref{tab:cmsize}\label{tab:ec-cmsize}}
\small\begin{tabular}{@{}rrrrrrrrrrrr@{}}
\toprule
 & & \multicolumn{3}{c}{Corrected eSGM} & \multicolumn{3}{c}{eSGM, literal} & \multicolumn{3}{c}{eSGM, relaxed} & \\\cmidrule(lr){3-5}\cmidrule(lr){6-8}\cmidrule(lr){9-11}
$|I|$ & $m$ & $|S|$ & NE & Time & $|S|$ & NE & Missed & $|S|$ & NE & Missed & \shortstack[r]{eSGM\\time}\\
\midrule
10 & 1 & 5 & 1 & 0.5 & 2 & 1 & 0 & 2 & 1 & 0 & 0.0\\
10 & 2 & 9 & 3 & 0.6 & 4 & 3 & 0 & 4 & 3 & 0 & 0.1\\
10 & 3 & 13 & 1 & 0.6 & 4 & 1 & 0 & 4 & 1 & 0 & 0.1\\
10 & 4 & 13 & 3 & 0.5 & 5 & 3 & 0 & 6 & 3 & 0 & 0.1\\
10 & 5 & 14 & 3 & 0.5 & 4 & 3 & 0 & 4 & 3 & 0 & 0.1\\
10 & 6 & 8 & 1 & 0.4 & 3 & 1 & 0 & 3 & 1 & 0 & 0.0\\
10 & 7 & 10 & 1 & 0.4 & 3 & 1 & 0 & 3 & 1 & 0 & 0.0\\
10 & 8 & 27 & 3 & 0.5 & 9 & 3 & 0 & 9 & 3 & 0 & 0.2\\
10 & 9 & 4 & 1 & 0.3 & 3 & 1 & 0 & 3 & 1 & 0 & 0.0\\
15 & 1 & 10 & 7 & 0.7 & 9 & 7 & 0 & 9 & 7 & 0 & 0.4\\
15 & 2 & 15 & 1 & 0.8 & 3 & 1 & 0 & 3 & 1 & 0 & 0.1\\
15 & 3 & 15 & 1 & 0.6 & 2 & 1 & 0 & 2 & 1 & 0 & 0.0\\
15 & 4 & 22 & 5 & 0.7 & 10 & 5 & 0 & 10 & 5 & 0 & 0.4\\
15 & 5 & 59 & 3 & 1.4 & 9 & 3 & 0 & 9 & 3 & 0 & 0.3\\
15 & 6 & 43 & 1 & 1.0 & 8 & 1 & 0 & 8 & 1 & 0 & 0.2\\
15 & 7 & 24 & 1 & 0.6 & 4 & 1 & 0 & 4 & 1 & 0 & 0.1\\
15 & 8 & 136 & 315 & 10.1 & 17 & 315 & 0 & 17 & 315 & 0 & 26.7\\
15 & 9 & 160 & 2{,}655 & 656 & 18 & 2{,}655 & 0 & 18 & 2{,}655 & 0 & 679\\
20 & 1 & 38 & 3 & 1.5 & 4 & 3 & 0 & 5 & 3 & 0 & 0.1\\
20 & 2 & 20 & 1 & 0.8 & 3 & 1 & 0 & 3 & 1 & 0 & 0.1\\
20 & 3 & 60 & 1 & 1.2 & 6 & 1 & 0 & 6 & 1 & 0 & 0.1\\
20 & 4 & 213 & 33 & 10.1 & 9 & 3 & 30 & 9 & 3 & 30 & 0.7\\
20 & 5 & 60 & 1 & 1.2 & 5 & 1 & 0 & 5 & 1 & 0 & 0.1\\
20 & 6 & 40 & 1 & 0.7 & 5 & 1 & 0 & 5 & 1 & 0 & 0.1\\
20 & 7 & 76 & 1 & 1.5 & 6 & 1 & 0 & 6 & 1 & 0 & 0.1\\
20 & 8 & 159 & 17 & 4.9 & 36 & 17 & 0 & 36 & 17 & 0 & 4.2\\
20 & 9 & 12 & 1 & 0.5 & 3 & 1 & 0 & 3 & 1 & 0 & 0.1\\
25 & 1 & 33 & 3 & 1.2 & 16 & 3 & 0 & 16 & 3 & 0 & 1.2\\
25 & 2 & 54 & 11 & 2.3 & 15 & 11 & 0 & 14 & 11 & 0 & 2.2\\
25 & 3 & 79 & 15 & 2.4 & 16 & 15 & 0 & 16 & 15 & 0 & 3.6\\
25 & 4 & 57 & 3 & 2.0 & 9 & 3 & 0 & 9 & 3 & 0 & 0.5\\
25 & 5 & 174 & 9 & 13.6 & 16 & 5 & 4 & 18 & 5 & 4 & 2.5\\
25 & 6 & 894 & 1 & 459 & 33 & 1 & 0 & 33 & 1 & 0 & 3.0\\
25 & 7 & 226 & 25 & 17.6 & 29 & 25 & 0 & 29 & 25 & 0 & 14.0\\
25 & 8 & 1{,}056 & 3 & 530 & 60 & 3 & 0 & 63 & 3 & 0 & 6.9\\
25 & 9 & 64 & 9 & 0.8 & 9 & 9 & 0 & 9 & 9 & 0 & 0.5\\
30 & 1 & 20 & 1 & 1.1 & 2 & 1 & 0 & 2 & 1 & 0 & 0.1\\
30 & 2 & 281 & 5 & 43.5 & 7 & 1 & 4 & 7 & 1 & 4 & 0.3\\
30 & 3 & 1{,}123$^\dagger$ & -- & TL & 27 & 5 & -- & 27 & 5 & -- & 5.1\\
30 & 4 & 872 & 4 & 279 & 161 & 4 & 0 & 159 & 4 & 0 & 51.4\\
30 & 5 & 214 & 3 & 10.7 & 107 & 3 & 0 & 105 & 3 & 0 & 32.6\\
30 & 6 & 259 & 9 & 17.5 & 10 & 9 & 0 & 10 & 9 & 0 & 1.0\\
30 & 7 & 2{,}006$^\dagger$ & -- & TL & 66 & 276 & -- & 66 & 276 & -- & 102\\
30 & 8 & 1{,}837$^\dagger$ & -- & TL & 193$^\dagger$ & -- & -- & 201$^\dagger$ & -- & -- & TL\\
30 & 9 & 2{,}143$^\dagger$ & -- & TL & 47 & 423 & -- & 47 & 423 & -- & 144\\
\bottomrule
\end{tabular}
\par\smallskip
\begin{minipage}{\linewidth}\footnotesize $|S|=|S^1|+|S^2|$ at termination. NE: number of Nash equilibrium supports returned. Missed: equilibrium supports found by the corrected eSGM that are not contained in the final sample of the eSGM. Time in seconds; eSGM time is the larger of the two readings, so it can differ from Table~\ref{tab:cmsize}, which reports the literal reading. $^\dagger$Time limit (TL); $|S|$ at that time.\end{minipage}

\end{table}

\ecompanionsection{Further Details on Examples~\ref{ex:main} and~\ref{ex:pure}}\label{ec:example}

\paragraph{Initial samples.} We implemented the eSGM for knapsack games whose action sets can be enumerated, with subproblem~I keeping all solutions of \cm\ (19) and subproblem~II collecting all profiles that satisfy \cm\ (21) and (22) (Section~\ref{sec:num}). In Example~\ref{ex:main}, the eSGM misses an equilibrium from 8 of the 16 singleton initial samples under the order of \cm's Figure~1 and the literal reading of \cm\ (22), from 6 under the relaxed reading, and from 4 under either reading if both subproblems are solved in every iteration; from the other singleton samples it returns all three equilibria. The counts depend on the implementation; if subproblem~I keeps only maximizers of \cm\ (18), they are 10 and 8 in the order of \cm's Figure~1 (literal and relaxed reading) and 6 and 4 if both subproblems are solved in every iteration. Example~\ref{ex:main} therefore also contradicts the claimed independence of the initialization.

\paragraph{Robustness.} Every inequality that determines the trace in the proof of Proposition~\ref{prop:main}, including the choice of $x_{LB}$, holds with a margin of at least $1$, and each payoff is the sum of at most two parameters, so the same trace occurs whenever every parameter is perturbed by less than $\frac14$. Since the game is nondegenerate, each of its equilibria is the unique solution of the indifference equations on its support, and every strategy outside the support is a strictly worse reply. Hence all three equilibria persist, with the same supports, under sufficiently small perturbations, and the eSGM still misses two of them. The bound $\frac14$ concerns the trace only; $e_2$ and $e_3$ can disappear under larger perturbations. Adding items $d$ with $v^p_d+\max(c^{pq}_d,0)<0$ for both players does not change the equilibria, because every strategy that includes such an item is strictly dominated by the same strategy without it. We generated 200 random instances with $|I|\in\{4,\dots,7\}$ in this way from Example~\ref{ex:main}. In them, $v$ and $c$ of items 1, 2 and 3 are scaled by 10, the integer weights are in $[40,60]$ for these items and in $[0,100]$ for the others, and the budgets are in $[60,79]$, so that they admit any single one of items 1, 2 and 3 but no two of them. In every instance, the eSGM initialized with $x_{LB}$ again returned only $e_1$, under both readings of \cm\ (22) and both orders of the subproblems.

\paragraph{Constructing such examples.} Example~\ref{ex:main} can be obtained from a mixed-integer linear program whose unknowns are the twelve parameters $\theta=(v^1,c^{12},v^2,c^{21})$. With three items and unit budgets, every payoff is linear in $\theta$: $\Pay^1(t_i,t_j)$ equals $v^1_i$, plus $c^{12}_i$ if $i=j$, $\Pay^2(t_i,t_j)$ equals $v^2_j$, plus $c^{21}_j$ if $i=j$, and a player who plays $t_0$ receives $0$. We fix the structure the game should have and write each requirement as linear constraints on $\theta$.
\begin{enumerate}
\item[(i)] \emph{Trace.} $x_{LB}=(t_2,t_3)$. In the first iteration, at $S=\{t_2\}\times\{t_3\}$, subproblem~I adds $t_3$ to $S^1$ and $t_2$ to $S^2$ and nothing else, and every pure profile with a component in $\{t_0,t_1\}$ violates \cm\ (21). In the second iteration, at $S=\{t_2,t_3\}\times\{t_2,t_3\}$, $t_3$ strictly dominates $t_2$ for player~1, $t_2$ is the best response of player~2 to $t_3$, subproblem~I is empty, and every pure profile outside $S$ violates \cm\ (21).
\item[(ii)] \emph{Proposition~\ref{prop:nopure}.} Against every sampled strategy of player~2, $t_3$ yields more to player~1 than $t_0$ and $t_1$ yield against any sampled strategy, and symmetrically $t_2$ for player~2; this implies part~(a) for all mixed profiles supported on the sample. Against every pure strategy of the competitor, $t_0$ and $t_1$ of player~2 and $t_0$ of player~1 are worse than $t_2$ or $t_3$, as in part~(b) and (G1).
\item[(iii)] \emph{(G3) and Remark~\ref{rem:robust}(ii).} $t_1$ is the best response of player~1 to $t_1$ among $t_1$, $t_2$ and $t_3$, but $(t_1,t_1)$ violates \cm\ (21) for player~2; from $\{t_3\}\times\{t_1\}$, subproblem~I adds $t_1$ to $S^1$ and $t_2$ to $S^2$.
\item[(iv)] \emph{Missed equilibria.} For $e_2=(a\,t_1+(1-a)\,t_3,\ b\,t_1+(1-b)\,t_2)$ and $e_3=(g\,t_1+(1-g)\,t_3,\ d\,t_1+(1-d)\,t_3)$ with fixed probabilities $a,b,g,d$, the indifference conditions on the supports are linear equations in $\theta$, and the strategies outside the supports are required to be strictly worse.
\item[(v)] \emph{Pareto dominance.} With the probabilities fixed, the payoffs of $e_1$, $e_2$ and $e_3$ are linear in $\theta$, and $e_3$ is required to give both players more than $e_1$ and $e_2$.
\end{enumerate}
A requirement that a profile violates \cm\ (21), or that a strategy is worse than $t_2$ or $t_3$, is a disjunction over several comparisons; we linearize it by fixing the comparison that fails, for example that $(t_1,t_1)$ violates \cm\ (21) for player~2 because $t_3$ is better for player~2 against $t_1$. Every comparison of the trace and every other strict inequality in (i) to (iii) and (v) is required with a margin of at least $1$, the strict inequalities in (iv) with a margin of $\frac13$, the parameters are integers in $[-100,100]$, and the objective minimizes $\sum_k|\theta_k|$. The resulting program has 12 integer unknowns, 87 inequalities and 4 equations. Nondegeneracy and the absence of further equilibria are not linear conditions, so every solution is checked afterwards: we compute all extreme equilibria in exact arithmetic, test nondegeneracy, and run the eSGM from $x_{LB}$ under both readings of \cm\ (22), both orders of the subproblems and both versions of subproblem~I, as well as the per-player variant of Proposition~\ref{prop:nopure}. For probabilities in $\{\frac13,\frac12,\frac23\}$, 9 of the 81 programs are feasible, all nine solutions pass these checks, and the smallest objective value, $36$, is attained for $(a,b,g,d)=(\frac13,\frac13,\frac23,\frac23)$ by the parameters of Example~\ref{ex:main}.

\paragraph{Example~\ref{ex:pure} with maximizers only.} If subproblem~I keeps only a maximizer of \cm\ (18), it adds only $t_2$ to $S^2$ in the second iteration; the third iteration has the same $\Phi_S$, the remaining strategy $t_0$ of player~2 yields $0<2$, and the only profile with two unsampled components, $(t_2,t_0)$, violates \cm\ (21) for player~1 because $\Pay^1(t_2,t_0)=-3<0=\Pay^1(t_0,t_0)$, so the eSGM terminates with the same result.

\ecompanionsection{Lot-Sizing and Facility Location Games}\label{ec:lotsizing}

\paragraph{Pricing for lot-sizing games.} For each player, the state in period $t$ is the last setup period at or before $t$, or a separate state if the player has not set up yet; it also records whether the player sets up in $t$. By \cm\ (EC.4), (EC.7) and (EC.8), the period payoff $R_t(u^p,u)$ of player $p$ is a function of its own state $u^p$ and the competitors' joint state $u$, and the setup costs are a function of the own schedule. In the competitor network, the nodes in period $t$ are the joint states $u$, and from one period to the next each competitor either keeps its last setup period or sets up in the new period. The pricing model has a binary path for the player's own schedule in its own network of states, with own-state indicators $o_{t,u^p}\in\{0,1\}$, a unit flow in the competitor network with node throughputs $z_{t,u}\in[0,1]$, and a variable $w_{t,u^p}=o_{t,u^p}\sum_uR_t(u^p,u)z_{t,u}$ for each own state, linearized exactly because $o_{t,u^p}$ is binary. For each sampled schedule $s$, the constraint is $\sum_{t,u^p}w_{t,u^p}-f^p|x|\ge\sum_{t,u}R_t(u^p_t(s),u)z_{t,u}-f^p|s|$, and no-good cuts exclude the sampled schedules. With $n$ players, the competitor network has $O(T^n)$ nodes and at most $2^{n-1}$ successors for each node; for two players, the model has $T$ binary variables and $O(T^2)$ continuous variables.

\paragraph{Experiments with lot-sizing games.} We generated 10 two-player instances for each $T\in\{10,20,50\}$ with the generator of \cm\ (Section~EC.5.2 of their e-companion): $a_t$ uniform on $\{20,\dots,30\}$, $b_t$ uniform on $\{3,4,5\}$, setup cost $f^p=1$, and $c^p_t=\bar c^p(1-0.35\,t/T)$ with $\bar c^p$ uniform on $\{29,30,31\}$. In \cm\ (EC.8), the price in period $t$ is formed by the players with a setup in $t$, whereas by \cm\ (EC.7) a player that has set up before $t$ can also sell in $t$. We ran two price conventions: ``Setup in period $t$,'' the literal reading of \cm\ (EC.8), and ``Setup at or before $t$,'' in which the price is formed by every player that has set up at or before $t$, including a player whose quantity under \cm\ (EC.7) is zero; in both, the period payoff depends only on the players' last setup periods, so the pricing problem of Section~\ref{sec:affine} is exact. The corrected eSGM uses pricing only. The initial sample consists of $x_{LB}$ and the best responses to 200 random beliefs, each a random mixture of at most three random schedules of the competitor. When the pricing problem is feasible, a best response $b$ to the node throughputs $z$ is added if $b\notin S^p$, and the priced schedule is added otherwise; best responses to $z$ are computed by dynamic programming over the player's own network. Every sampled schedule is then a best response to some belief, so by Proposition~\ref{prop:undominated} the final sample is exactly $U^p$; on enumerated games with $T\in\{6,8,10\}$, the final samples equaled $U^1$ and $U^2$ and the equilibrium supports equaled those of the full game. The pricing problem is solved only until a solution with nonnegative gap is found or the bound drops below $-10^{-7}$. Every returned equilibrium was certified by exact best responses over all $2^T$ schedules, computed by dynamic programming. Table~\ref{tab:lotsizing} reports the results, with the computing environment of Appendix~\ref{ec:cmsize}.

\begin{table}[htbp]
\centering
\caption{Corrected eSGM on Two-Player Lot-Sizing Games from the Generator of \cm\ (10 Games per Row)\label{tab:lotsizing}}
\begin{tabular}{@{}lrrrrrr@{}}
\toprule
\shortstack[l]{Price\\formed by} & $T$ & Solved & \shortstack[r]{NE, mean\\(max)} & \shortstack[r]{Mixed NE,\\mean} & \shortstack[r]{$|S^1|+|S^2|$,\\mean} & \shortstack[r]{Time (s),\\median (max)}\\
\midrule
Setup in period $t$ & 10 & 10 & 1.6 (3) & 0.3 & 7.9 & 0.3 (0.5)\\
 & 20 & 10 & 9.6 (31) & 6.6 & 34.0 & 2.1 (15.4)\\
 & 50 & 0 & -- & -- & -- & TL\\
Setup at or before $t$ & 10 & 10 & 1.6 (5) & 0.4 & 21.6 & 0.6 (1.8)\\
 & 20 & 10 & 1.4 (3) & 0.2 & 67.7 & 65.6 (256)\\
 & 50 & 0 & -- & -- & -- & TL\\
\bottomrule
\end{tabular}
\par\smallskip
\begin{minipage}{\linewidth}\footnotesize NE: Nash equilibria, counted by their supports. Time limit (TL) of 1{,}800 seconds per game. For $T=50$, in 19 of the 20 runs, the time limit was reached while pricing player~1, before pricing began for player~2.\end{minipage}
\end{table}

The pricing problems take almost all of the time. For $T=50$, a single call takes on average from about 4 seconds to about 2 minutes, and each call adds one schedule, so the certificate does not scale to this size in its present form.

\paragraph{Facility location games.} The benchmark data used by \cm\ for this game were not available to us, so we generated synthetic instances with $L$ locations, which are also the customers, placed uniformly at the density of \cm\ (50 locations on a $100\times100$ square), three designs per location with integer attractiveness and fixed cost increasing in the design, and integer demands; $\beta=0.5$ and $d_{\max}=20$. For each customer $j$, let $N(j)$ be the locations in range of $j$. A local configuration assigns to each location in $N(j)$ no facility or one design within the budget. The relaxed pricing problem uses a distribution over the competitor's local configurations for each customer, whose location-design marginals equal $\bar y$ restricted to $N(j)$, with $\bar y$ in the linear programming relaxation of the competitor's action set; the player's own local configurations are binary, so that the payoff terms are exact. Customers with more than 2{,}000 local configurations fall back to a coarser relaxation that groups the competitor's attraction values into intervals. On seven enumerated games with $L\in\{8,10\}$, the final sample always contained $U^p$, the equilibrium supports equaled those of the full game, and the final sample exceeded $|U^p|$ by at most $5$ strategies per player. On games with $L=50$ and budgets $(10,10)$ or $(10,20)$, the pricing problems became infeasible in all six games, and the master problem completed the support enumeration at the threshold $\epsilon=10^{-6}$ of Appendix~\ref{ec:cmsize} in four of them within four hours; with budgets $(20,20)$ or $(20,40)$, the pricing problem did not terminate within four hours, and with budgets $(40,40)$ the pricing model exceeded the available memory.

\ecompanionsection{Enumerated Games}\label{ec:small}

This section gives further details on the experiments with enumerated action sets in Section~\ref{sec:num}.

\paragraph{Implementation.} Subproblem~II collects all profiles that satisfy \cm\ (21) and (22). Since the cuts and the reduction step of \cm\ only remove candidates, this is the most permissive version of each reading in any single iteration; because trajectories depend on which strategies are added, the miss rates of other implementations may differ. The corrected eSGM solves $\textup{PR}^p(S)$ by one linear feasibility problem for each unsampled strategy and adds the priced strategy with the lowest index. The sets $U^p$ of strategies that are not strictly dominated were computed by one linear program for each strategy. Ties in $x_{LB}$ are broken in favor of the lexicographically smallest binary vector.

\paragraph{Sample sizes.} The final sample of the corrected eSGM can be larger than $U^1\cup U^2$ because subproblem~I can add strategies that are weakly profitable against an equilibrium of the sampled game, and the pricing step can add strategies that are dominated only by unsampled strategies. The corrected eSGM samples 26\% to 46\% of all strategies, against 22\% to 45\% that are not strictly dominated, 17\% to 42\% for the eSGM under the literal reading, and 14\% to 38\% used in some equilibrium. The ratio between the unrounded average fractions of the corrected eSGM and the eSGM in Table~\ref{tab:num} grows with $|I|$, from 1.10 to 1.24 in class \cm\ and from 1.25 to 1.68 in class Single.

\paragraph{Random bimatrix games.} We also implemented the same methods for random $k\times k$ bimatrix games with payoffs drawn uniformly from $[0,1]$, which are nondegenerate with probability one, starting from a random singleton sample. We used 400 games for each $k\in\{3,\dots,6\}$ and 200 games for $k\in\{7,8\}$, and computed their equilibria by support enumeration in floating-point arithmetic. The eSGM missed an equilibrium in 7.5\% to 43.0\% of the games under the literal reading and in 2.8\% to 29.5\% under the relaxed reading. The corrected eSGM never missed an equilibrium and sampled 88\% to 96\% of all strategies, against 52\% to 62\% used in some equilibrium.

\end{document}